\documentclass[pdflatex,sn-mathphys-num]{sn-jnl}
\usepackage{amsmath,amssymb,amsfonts}
\usepackage{amsthm}
\usepackage{tikz-cd}
\numberwithin{equation}{section}

\theoremstyle{thmstyleone}
\newtheorem{theorem}{Theorem}
\newtheorem{proposition}[theorem]{Proposition}
\newtheorem{corollary}[theorem]{Corollary}

\theoremstyle{thmstyletwo}
\newtheorem{example}{Example}
\newtheorem{remark}{Remark}

\theoremstyle{thmstylethree}
\newtheorem{definition}{Definition}

\usepackage{lmodern}
\DeclareRobustCommand{\textcommabelow}[1]{\leavevmode\hbox{\ooalign{\hfil#1\hfil\cr\hidewidth\raisebox{-.6ex}{,}\hidewidth\cr}}}
\begin{document}

\title[A homological algebra approach to some functional equations]{A homological algebra approach to some functional equations}

\author[1]{\fnm{Raul} \sur{Dolha}}\email{Raul.Dolha@campus.utcluj.ro}

\author*[1]{\fnm{Dorian} \sur{Popa}}\email{Popa.Dorian@math.utcluj.ro}

\author[1]{\fnm{Mircea Dan} \sur{Rus}}\email{rus.mircea@math.utcluj.ro}

\author[1]{\fnm{Constantin-Cosmin} \sur{Todea}}\email{constantin.todea@math.utcluj.ro}

\affil[1]{\orgdiv{Department of Mathematics}, \orgname{Technical University of Cluj-Napoca}, \orgaddress{\street{28 Memorandumului Street}, \city{Cluj-Napoca}, \postcode{4000114}, \country{Romania}}}

\nocite{Acz,Bau,Benson,Bu,Cholewa1984,DavisonEbanks1998,Ebanks2015,%
Forti1987,FripertingerSchwaiger2025,Greenleaf,Gromov1982,Hyers1941,%
Jo,Ka,Mad,PaicuPopaRus,PopaRusJvNgroups,PRT,Prunescu2007,Skof1983,%
Ste,Vi,Wei,Yang2004}

\abstract{We give a common setting to study, using homological algebra, the Cauchy, Sincov, d'Alembert and Jordan--von Neumann functional equations. Associative operators acting on functions of one variable define cochain complexes when their lifts satisfy the exchange law. We prove a finite evaluation criterion for contractibility and give the contracting homotopy explicitly,  for the cochain complexes that we introduce. For the Cauchy and Jordan--von Neumann operators, translation-invariant means give contracting homotopy on all functions over suitable torsion groups and on bounded scalar functions over every abelian group. The latter contracting homotopy yield Ulam stability in every degree, with constants $1$ and $1/2$, respectively.}
\maketitle

\section{Introduction}\label{sec1}
We study functional equations of the form $d^nf=E$, where $d^n$ is a differential in a cochain complex of functions. The identity $d^{n+1}\circ d^n=0$ gives a necessary condition on the prescribed function $E$ and $n\in \mathbb{Z}, n\geq 0.$ Exactness makes this condition sufficient, and a contracting homotopy gives a particular solution and a description of all solutions.

The associative operators introduced by Popa, Rus and Todea in \cite{PRT} include composition operators, the two embeddings, the Cauchy difference, the d'Alembert and the Jordan--von Neumann operators. Their lifts satisfy cocycle identities on their images. We study the cochain complexes obtained by taking alternating sums of these lifts. We also introduce characters, which define outer cofaces and place the Sincov equations in the same setting.

Several instances are classical. The complex of the Cauchy difference is, up to sign, the standard complex of group cohomology \cite[Section~3.4]{Benson}. M\u{a}du\textcommabelow{t}a, Popa and S\^ingeorzan \cite{Mad} studied the inhomogeneous Sincov equation
\begin{equation*}\label{eq31}
 f(y,z)-f(x,z)+f(x,y)=E(x,y,z)
\end{equation*}
(with their notations  it is $-E$) and its compatibility equation, including their solution sets and Ulam stability. Our formulation treats all orders together as an application of one contracting homotopy criterion. For the inhomogeneous Jordan--von Neumann equation, an integral reconstruction for twice continuously differentiable data was obtained in \cite{PaicuPopaRus}; a constructive inverse under other hypotheses is studied in \cite{PopaRusJvNgroups}. We follow \cite{Acz} for a general exposition of functional equations (Sincov functional equations) and we mention \cite[Sections 4.2, 4.3]{Ste} for functional equations in an algebraic context: Jordan--von Neumann, d'Alembert, Cauchy.

Our main criterion uses a finite linear combination of evaluations of $T[f]$ to recover $f$. It contracts the inner complex and, when a weight is available, a complex with one outer coface. For the Cauchy and Jordan--von Neumann operators we replace the finite average by a translation-invariant mean. We distinguish carefully between means on all functions and means on bounded functions. The bounded version applies to every abelian group and gives a uniform stability estimate in every degree. The degree-one estimates agree with the classical stability results for the additive and quadratic equations. We do not claim these classical cases as new. For similar approaches we mention: \cite{Bau}, \cite{Vi} where the fundamental equation of information theory as cocycle equation and by derived functors is studied, \cite{FripertingerSchwaiger2025}, \cite{Prunescu2007}, \cite{Ebanks2015} the cocycle  functional equations in algebraic context, and   \cite{Bu} for Ulam stability by bounded cohomology.

Section~\ref{sec:preliminaries} fixes the notation. Characters and the corresponding complexes are introduced in Section~\ref{sec:characters}. Section~\ref{sec:contractions} proves the contracting homotopy criterion, in its main result Theorem \ref{hx:thm:contraction}. In Section~\ref{sec:applications} we apply the criterion of Section ~\ref{sec:contractions} to composition operators, Sincov equations (Corollary~\ref{hx:cor:sincov}) and the d'Alembert operator (Proposition~\ref{ct:dalembert}). In Section~\ref{sec:means} we treat the Cauchy and Jordan--von Neumann operators by invariant means.

\section{Preliminaries}\label{sec:preliminaries}
Let $R$ be a commutative ring and let $M$ be an $R$-module. A cochain complex $(C^*,d^*)$ is a sequence
\[
\begin{tikzcd}[column sep=1.25em]
0 \arrow[r] &
C^0 \arrow[r, "d^0"] &
C^1 \arrow[r, "d^1"] &
C^2 \arrow[r, "d^2"] &
\cdots \arrow[r] &
C^{n-1} \arrow[r, "d^{n-1}"] &
C^n \arrow[r, "d^n"] &
C^{n+1} \arrow[r] &
\cdots
\end{tikzcd}
\]
of $R$-modules and $R$-module homomorphisms $d^n:C^n\to C^{n+1}$ satisfying $d^{n+1}\circ d^n=0$ for every $n\geq0$. We set $d^{-1}=0$. The $n$-th cohomology $R$-module is
\[
 \mathrm H^n(C^*,d^*)
 =\operatorname{Ker}d^n/\operatorname{Im}d^{n-1}
 =\{f+\operatorname{Im}d^{n-1}:f\in\operatorname{Ker}d^n\}.
\]
The elements of the kernel and image are called $n$-cocycles and $n$-coboundaries, respectively. The complex is exact in degree $n$ if these two submodules agree, or equivalently if $\mathrm H^n(C^*,d^*)=0$.
For a prescribed $E\in C^{n+1}$, we consider the homogeneous and inhomogeneous cocycle equations
\begin{equation*}
 d^nf=0,\qquad d^nf=E.
\end{equation*}
If $f_0$ is one solution of the second equation, its solution set is $f_0+\operatorname{Ker}d^n$. In particular, when $\mathrm H^n(C^*,d^*)=0$ it is $f_0+d^{n-1}(C^{n-1})$. The condition $d^{n+1}E=0$ is necessary for solvability and is sufficient when $\mathrm H^{n+1}(C^*,d^*)=0$. A contracting homotopy is a family of $R$-linear maps $h^m:C^m\to C^{m-1}$ satisfying
\begin{equation}\label{ct:contraction}
 d^{m-1}\circ h^m+h^{m+1}\circ d^m=\operatorname{id}_{C^m}\qquad(m\geq0).
\end{equation}
We take $h^0=0$ and all maps outside the range of the complex to be zero. Such a complex is called \emph{contractible} (equivalently, \emph{split exact}). For every cocycle $E\in C^{n+1}$, its inhomogeneous equation has the solution set
\begin{equation*}
 \{f:d^nf=E\}=h^{n+1}E+d^{n-1}(C^{n-1}).
\end{equation*}
Indeed, $d^nh^{n+1}E=E$ by (\ref{ct:contraction}), and exactness describes the difference of two solutions. These are standard facts about cochain complexes; see \cite{Wei}.

Let $G$ be a non-empty set and let $\mathcal H^n=M^{G^n}$ for $n\geq1$, with pointwise operations. Let $T:\mathcal H^1\to\mathcal H^2$ be $R$-linear. Its lift in the $i$-th slot is the map
\[
\begin{aligned}
 T_n^{[i]} &: \mathcal H^n\longrightarrow\mathcal H^{n+1},\\
 (T_n^{[i]}\psi)(x_1,\ldots,x_{n+1})
 &=T[\psi(x_1,\ldots,x_{i-1},\,\cdot\,,x_{i+2},\ldots,x_{n+1})](x_i,x_{i+1}),
\end{aligned}
\]
where $1\leq i\leq n$ \cite[Definition~2.1]{PRT}. The operator $T$ is called associative if
\begin{equation*}\label{eq:operator-associativity}
 T_2^{[1]}\circ T=T_2^{[2]} \circ T.
\end{equation*}
Associativity implies
\begin{equation}\label{eq:slot-propagation}
 T_{n+1}^{[i]}\circ T_n^{[i]}=T_{n+1}^{[i+1]}\circ T_n^{[i]}
 \qquad(1\leq i\leq n)
\end{equation}
by \cite[Proposition~3.1]{PRT}. We also require the exchange law
\begin{equation}\label{eq:operator-exchange}
 T_{n+1}^{[i]}\circ T_n^{[j]}=T_{n+1}^{[j+1]}\circ T_n^{[i]}
 \qquad(1\leq i<j\leq n).
\end{equation}
This is an additional hypothesis, as \cite[Example~3.7]{PRT} shows. It holds for the finite evaluation operators used below \cite[Remark~3.6]{PRT}.

We shall use the following operators. For an associative law $*:G\times G\to G$, let $T_*[f](x,y)=f(x*y)$. The two embeddings are $J_1[f](x,y)=f(x)$ and $J_2[f](x,y)=f(y)$. On an abelian group $(G,+)$, let
\[
\begin{aligned}
 L_+[f](x,y)&=f(x+y),& L[f](x,y)&=f(x+y)-f(x)-f(y),\\
 P[f](x,y)&=f(x+y)+f(x-y),& Q[f](x,y)&=P[f](x,y)-2f(x)-2f(y).
\end{aligned}
\]
The operators $L$ (Cauchy difference), $P$ (d'Alembert) and $Q$ (Jordan--von Neumann) are associative by \cite[Propositions~2.8, ~2.9 and~2.10]{PRT} and their lifts satisfy (\ref{eq:operator-exchange}).

\section{Characters and cochain complexes}\label{sec:characters}
Throughout this section $T$ is associative and its lifts satisfy the exchange law. Together, (\ref{eq:slot-propagation}) and (\ref{eq:operator-exchange}) give
\begin{equation}\label{hx:eq:R}
 T_{n+1}^{[i]}\circ T_n^{[j]}=T_{n+1}^{[j+1]}\circ T_n^{[i]}
 \qquad(1\leq i\leq j\leq n).
\end{equation}
Let $c_v$ denote the constant function on $G$ (and on $G^2,$ by abuse of notation) with value $v\in M$, and let $\xi v\in \mathcal H^1$ denote $x\mapsto\xi(x)v$ for $\xi:G\to R$. We set $d_T^0=0$ and, for $n\geq1$, let
\[
 d_T^n=\sum_{i=1}^n(-1)^{i+1}T_n^{[i]}.
\]
The identities (\ref{hx:eq:R}) imply $d_T^{n+1}\circ d_T^{n}=0$; this is the case
$\xi'=\xi''=0$ of Proposition~\ref{hx:prop:cofaces}. The resulting cochain complex $(\mathcal H^*, d_T^*)$ is
\begin{equation}\label{eq:operator-complex}
\begin{tikzcd}[column sep=1.5em]
0 \arrow[r, "d_T^0"] &
\mathcal H^1 \arrow[r, "d_T^1"] &
\mathcal H^2 \arrow[r, "d_T^2"] &
\mathcal H^3 \arrow[r, "d_T^3"] &
\mathcal H^4 \arrow[r] &
\cdots
\end{tikzcd}
\end{equation}
which we shall call the \emph{inner complex} of $T$, with $d_T^1=T$ and zero module in degree zero. We  introduce next two maps, one at each end of the family of lifts, by using some functions which we call characters.
\begin{definition}\label{hx:def:character}
A function $\xi\colon G\to R$ is called a \emph{character} of $T$ if
\[
T[\xi v](x,y)=\xi(x)\,\xi(y)\,v
\]
for all $v\in M$ and all $x,y\in G$. An element $\kappa\in R$ is called a \emph{weight} of $T$ if $T[c_v]=\kappa\,c_v$ for every $v\in M$.
\end{definition}

The zero function is a character of every $T$. If $\kappa$ is a weight of $T$, then the constant function with value $\kappa$ is a character, because $T[\kappa c_v]=\kappa\,T[c_v]=\kappa^2c_v$. We denote this character by $\kappa$ as well.

For a function $\xi:G\rightarrow R$ and $n\geq1$, we define the $R$-linear maps $\lambda_n^\xi,\rho_n^\xi:\mathcal H^n\to\mathcal H^{n+1}$ by
\[
\begin{aligned}
(\lambda^{\xi}_n\psi)(x_1,\dots,x_{n+1})&=\xi(x_1)\psi(x_2,\dots,x_{n+1}),\\
(\rho^{\xi}_n\psi)(x_1,\dots,x_{n+1})&=\xi(x_{n+1})\psi(x_1,\dots,x_n),
\end{aligned}
\]
for any $x_1,\dots, x_{n+1}\in G.$
When we consider two characters $\xi'$ and $\xi''$ of $T$, we place these maps at the two ends of the family of lifts:
\[
 \lambda_n^{\xi'},\quad T_n^{[1]},\ldots,T_n^{[n]},\quad\rho_n^{\xi''}.
\]
The first and last maps are called the left and right \emph{outer cofaces}, respectively; the lifts are the \emph{inner cofaces}. The coface identities are the compatibility relations stated in Proposition~\ref{hx:prop:cofaces}; they ensure that the alternating sum of these maps is a differential. To define the outer cofaces also in degree zero, we let $\mathcal H^0=M$. This agrees with $\mathcal H^n=\operatorname{Map}(G^n,M)$, since $G^0$ has exactly one element and $\operatorname{Map}(G^0,M)$ is naturally identified with $M$. For $v\in M$ we define
\[
 (\lambda_0^\xi v)(x)=(\rho_0^\xi v)(x)=\xi(x)v\qquad(x\in G).
\]
Thus $\lambda_0^\xi$ and $\rho_0^\xi$ are maps from $M$ to $\mathcal H^1$.

For a function $\xi\colon G\to R$ let $J_1^{\xi},J_2^{\xi}\colon\mathcal H^1\to\mathcal H^2$
be the operators defined by
\[
J_1^{\xi}[f](x,y):=\xi(y)f(x),\qquad J_2^{\xi}[f](x,y):=\xi(x)f(y).
\]
For $\xi=1$ they are the embeddings $J_1$ and $J_2$. The outer cofaces are lifts of these
operators. Indeed, by the definition of the lift, for $n\geq1$, $\psi\in\mathcal H^n$ and
$x_1,\ldots,x_{n+1}\in G$,
\[
\begin{aligned}
\bigl((J_2^\xi)_n^{[1]}\psi\bigr)(x_1,\ldots,x_{n+1}) &=\xi(x_1)\psi(x_2,\ldots,x_{n+1}),\\
\bigl((J_1^\xi)_n^{[n]}\psi\bigr)(x_1,\ldots,x_{n+1}) &=\xi(x_{n+1})\psi(x_1,\ldots,x_n),
\end{aligned}
\]
so that $\lambda^{\xi}_n=(J_2^{\xi})^{[1]}_n$ and $\rho^{\xi}_n=(J_1^{\xi})^{[n]}_n$. The other
lifts of $J_1^\xi$ and $J_2^\xi$ are described in the proof of
Proposition~\ref{hx:prop:twist}.
\begin{proposition}\label{hx:prop:cofaces}
Let $\xi'$ and $\xi''$ be characters of $T$, not necessarily equal. For $n\ge0$ let
\[
d^{\,n}_0:=\lambda^{\xi'}_n,\qquad d^{\,n}_i:=T^{[i]}_n\quad(1\le i\le n),\qquad d^{\,n}_{n+1}:=\rho^{\xi''}_n .
\]
These maps satisfy the \emph{coface identities}
\[
 d^{\,n+1}_j\circ d^{\,n}_i=d^{\,n+1}_i\circ d^{\,n}_{j-1}
 \qquad(n\geq0,\ 0\leq i<j\leq n+2).
\]
Consequently the maps
\begin{equation}\label{hx:eq:delta}
\delta^{n}:=-\sum_{i=0}^{n+1}(-1)^i d^{\,n}_i=-\lambda^{\xi'}_n+d^{\,n}_T+(-1)^n\rho^{\xi''}_n\colon\mathcal H^{n}\to\mathcal H^{n+1}
\end{equation}
satisfy $\delta^{n+1}\circ\delta^{n}=0$ for every $n\ge0$.
\end{proposition}

\begin{proof}
Fix $n\ge0$, $\psi\in\mathcal H^{n}$ and $\mathbf x=(x_1,\dots,x_{n+2})\in G^{n+2}$. There are six cases we need to study.

\emph{Case $1\le i<j\le n+1$.} Here $d_j \circ d_i=T^{[j]}_{n+1}\circ T^{[i]}_n$ and $d_i\circ d_{j-1}=T^{[i]}_{n+1}\circ T^{[j-1]}_n$, and the two coincide by (\ref{hx:eq:R}), applied to the pair $(i,j-1)$.

\emph{Case $i=0$, $j=1$.} Let $v:=\psi(x_3,\dots,x_{n+2})$, or $v:=\psi$ when $n=0$. By the definition of the lift, $((d_1\circ d_0)\psi)(\mathbf x)$ is the value at $(x_1,x_2)$ of $T$ applied to the function $t\mapsto(\lambda^{\xi'}_n\psi)(t,x_3,\dots,x_{n+2})=\xi'(t)v$. Since $\xi'$ is a character, this value is $\xi'(x_1)\xi'(x_2)v$, which is $((d_0\circ d_0)\psi)(\mathbf x)$.

\emph{Case $i=0$, $2\le j\le n+1$.} The first variable is passive for the lift $T^{[j]}_{n+1}$, and $T$ is $R$-linear. Hence
\[
(d_jd_0\psi)(x)=\xi'(x_1)\,T\bigl[\psi(x_2,\dots,x_{j-1},\,\cdot\,,x_{j+2},\dots,x_{n+2})\bigr](x_j,x_{j+1})=((d_0\circ d_{j-1})\psi)(\mathbf x).
\]

\emph{Case $i=0$, $j=n+2$.} Both sides, evaluated at $\mathbf x$, equal $\xi'(x_1)\,\xi''(x_{n+2})\,\psi(x_2,\dots,x_{n+1})$.

\emph{Cases $1\le i\le n$, $j=n+2$ and $i=n+1$, $j=n+2$.} The arguments are analogous to those in the third and second cases, respectively, with the last variable in place of the first and $\xi''$ in place of $\xi'$.

For the last assertion, $\delta^{n+1}\circ \delta^n=\sum_{i,j}(-1)^{i+j}d^{\,n+1}_j\circ d^{\,n}_i$. The map $(j,i)\mapsto(i,j-1)$ is a bijection from the pairs with $i<j$ onto the pairs with $j\le i$. By the identities just proved it preserves the composite and changes the sign, so the sum vanishes.
\end{proof}

We therefore obtain the cochain complex $(\mathcal H^*,\delta^*)$
\[
\begin{tikzcd}[column sep=2em]
0 \arrow[r] &
\mathcal H^0=M \arrow[r, "\delta^0"] &
\mathcal H^1 \arrow[r, "\delta^1"] &
\mathcal H^2 \arrow[r, "\delta^2"] &
\mathcal H^3 \arrow[r] &
\cdots
\end{tikzcd}
\]
where $(\delta^0v)(x)=(\xi''(x)-\xi'(x))v$. The module $M$ in degree zero is the additional term used for this construction.

\begin{definition}\label{hx:def:complexes}
Let $\xi$ be a character of $T$. The complex $(\mathcal H^{n},\delta^n)_{n\ge0}$ of Proposition~\ref{hx:prop:cofaces} is called
\begin{itemize}
\item the \emph{right complex} of $(T,\xi)$ when $\xi'=0$ and $\xi''=\xi$, so that $\delta^n=d^{\,n}_T+(-1)^n\rho^{\xi}_n$;
\item the \emph{left complex} of $(T,\xi)$ when $\xi'=\xi$ and $\xi''=0$, so that $\delta^n=-\lambda^{\xi}_n+d^{\,n}_T$;
\item the \emph{two-sided complex} of $(T,\xi)$ when $\xi'=\xi''=\xi$, so that $\delta^n=-\lambda^{\xi}_n+d^{\,n}_T+(-1)^n\rho^{\xi}_n$.
\end{itemize}
\end{definition}

\begin{remark}\label{hx:rem:inner}
For $\xi'=\xi''=0$ the complex of Proposition~\ref{hx:prop:cofaces} differs from the inner
complex (\ref{eq:operator-complex}) only in degree zero, where it has $M$ instead of $0$,
with $\delta^0=0$. The cohomology of the inner complex in degree one is
$\operatorname{Ker}T$, the solution space of the homogeneous equation $T[f]=0$. In degree two
it is the quotient of the module of all $\psi\in\mathcal H^{2}$ with
$T^{[1]}_2[\psi]=T^{[2]}_2[\psi]$ by the image of $T$, so it vanishes exactly when the
cocycle identity of \cite[Proposition~6.1]{PRT} characterises the image of $T$.
\end{remark}
\begin{proposition}\label{hx:prop:twist}
Let $\xi$ be a character of $T$ and let $T^{\xi}:=T-J_1^{\xi}-J_2^{\xi}$, that is,
\[
T^{\xi}[f](x,y)=T[f](x,y)-\xi(y)\,f(x)-\xi(x)\,f(y).
\]
\begin{enumerate}
\item[\rm (i)] For every $n\ge1$,
\[
d^{\,n}_{T^{\xi}}=-\lambda^{\xi}_n+d^{\,n}_T+(-1)^n\rho^{\xi}_n .
\]
Thus the inner complex of $T^{\xi}$ is, in positive degrees, the two-sided complex of $(T,\xi)$.
\item[\rm (ii)] The operator $T^{\xi}$ is associative and its lifts satisfy the exchange law.
\item[\rm (iii)] The function $-\xi$ is a character of $T^{\xi}$, and $(T^{\xi})^{-\xi}=T$.
\end{enumerate}
\end{proposition}

\begin{proof}
(i) The lift is additive in the operator, so $d^{\,n}_{T^{\xi}}=d^{\,n}_T-\sum_{i=1}^{n}(-1)^{i+1}\bigl((J_1^{\xi})^{[i]}_n+(J_2^{\xi})^{[i]}_n\bigr)$. For $1\le k\le n+1$ let $D_k\colon\mathcal H^{n}\to\mathcal H^{n+1}$ be the operator that deletes the $k$-th variable and multiplies by $\xi$ of it, $(D_k\psi)(x_1,\dots,x_{n+1}):=\xi(x_k)\,\psi(x_1,\dots,\widehat{x_k},\dots,x_{n+1})$. By the definition of the lift, $(J_2^{\xi})^{[i]}_n=D_i$ and $(J_1^{\xi})^{[i]}_n=D_{i+1}$. The sum is therefore $\sum_{i=1}^{n}(-1)^{i+1}(D_i+D_{i+1})$, which telescopes to \[D_1+(-1)^{n+1}D_{n+1}=\lambda^{\xi}_n+(-1)^{n+1}\rho^{\xi}_n.\]

(ii) By (i) and Proposition~\ref{hx:prop:cofaces}, \[(T^{\xi})^{[1]}_2\circ T^{\xi}-(T^{\xi})^{[2]}_2\circ T^{\xi}=d^{\,2}_{T^{\xi}}\circ d^{\,1}_{T^{\xi}}=0,\] so $T^{\xi}$ is associative. Using the lift formulas in (i) for $J_1^{\xi}$ and $J_2^{\xi}$, the exchange law for $T$, and the $R$-linearity of $T$ when exactly one of the two operators is $T$, we obtain $A^{[i]}_{n+1}\circ B^{[j]}_n=B^{[j+1]}_{n+1}\circ A^{[i]}_n$ for $1\le i<j\le n$ and all $A,B\in\{T,J_1^{\xi},J_2^{\xi}\}$. The exchange law for $T^{\xi}$ then follows by additivity.

(iii) For $v\in M$ and $x,y\in G$,
\[
T^{\xi}[\xi v](x,y)=\xi(x)\xi(y)v-\xi(y)\xi(x)v-\xi(x)\xi(y)v=-\xi(x)\xi(y)v,
\]
so $T^{\xi}[(-\xi)v](x,y)=(-\xi)(x)\,(-\xi)(y)\,v$. Finally $(T^{\xi})^{-\xi}=T^{\xi}+J_1^{\xi}+J_2^{\xi}=T$.
\end{proof}

$T^{\xi}$ is called the \emph{twist} of $T$ by $\xi$.

\begin{example}\label{hx:ex:characters}
In each item, a function $\xi$ with the stated property is a character.
\begin{enumerate}
\item[\rm (a)] \emph{The translation operator.} Let $G$ be a semigroup, written additively, and let $L_+[f](x,y):=f(x+y)$. A sufficient condition for a function $\xi\colon G\to R$ to be a character of $L_+$ is $\xi(x+y)=\xi(x)\xi(y)$ for all $x,y\in G$. In particular $1$ is a weight, hence it is a character. The two-sided complex of $(L_+,1)$ has the differential
\[
\begin{aligned}
(\delta^n\psi)(x_1,\dots,x_{n+1})
 &=-\psi(x_2,\dots,x_{n+1})
   +\sum_{i=1}^{n}(-1)^{i+1}\psi(\dots,x_i+x_{i+1},\dots)\\
 &\quad+(-1)^n\psi(x_1,\dots,x_n).
\end{aligned}
\]
When $G$ is a group, we may view $M$ as a $G$-module with the trivial action, that is, $g\cdot v=v$ for every $g\in G$ and $v\in M$. The two-sided complex of $(L_+,1)$ is then the group cochain complex of $G$ with coefficients in $M$, with all differentials multiplied by $-1$. Hence its cohomology is $\mathrm{H}^n(G;M)$ \cite[Section~3.4]{Benson}. The twist of $L_+$ by $1$ is the Cauchy difference $L:=L_+-J_1-J_2$, and the twist by the character $\xi$ is $f(x+y)-\xi(y)f(x)-\xi(x)f(y)$.
\item[\rm (b)] \emph{The second embedding.} The operator $J_2[f](x,y)=f(y)$ has the weight $1$. The right complex of $(J_2,1)$ has the differential
\[
(\delta^n\psi)(x_1,\dots,x_{n+1})=\sum_{i=1}^{n+1}(-1)^{i+1}\psi(x_1,\dots,\widehat{x_i},\dots,x_{n+1}),
\]
because $(J_2)^{[i]}_n$ deletes the $i$-th variable and $\rho^{1}_n$ deletes the last one, as in the proof of Proposition~\ref{hx:prop:twist}{\rm (i)}.
\item[\rm (c)] \emph{The d'Alembert operator.} Let $G$ be an abelian group and $P[f](x,y)=f(x+y)+f(x-y)$. A function $\xi\colon G\to R$ is a character of $P$ when $\xi(x+y)+\xi(x-y)=\xi(x)\xi(y)$. If $2$ is invertible in $R$, these are the functions $\xi=2g$ with $g$ a solution of d'Alembert's functional equation $g(x+y)+g(x-y)=2g(x)g(y)$. In particular $2$ is a weight, hence it is a character and the twist of $P$ by $2$ is the Jordan--von Neumann operator $Q=P-2J_1-2J_2$.
\item[\rm (d)] \emph{Twists.} The Cauchy difference $L=L_+-J_1-J_2$ is the twist of $L_+$ by $1$. It has characters of the form $\xi-1$, with $\xi$ as in {\rm (a)}, and in particular the weight $-1$; its twist by $-1$ is $L_+$. The Jordan--von Neumann operator $Q=P-2J_1-2J_2$ is the twist of $P$ by $2$. It has the weight $-2$, and its twist by $-2$ is $P$. By Proposition~\ref{hx:prop:twist}{\rm (i)}, the inner complex of $Q$ is the two-sided complex of $(P,2)$:
\[
\begin{aligned}
(d_Q^n\psi)(x_1,\dots,x_{n+1})
 &=-2\psi(x_2,\dots,x_{n+1})
   +\sum_{i=1}^{n}(-1)^{i+1}\psi(\dots,x_i+x_{i+1},\dots)\\
 &\quad+\sum_{i=1}^{n}(-1)^{i+1}\psi(\dots,x_i-x_{i+1},\dots)
   +(-1)^n2\psi(x_1,\dots,x_n).
\end{aligned}
\]
\end{enumerate}
\end{example}

\begin{remark}\label{hx:rem:needed}
The hypothesis that $\xi'$ and $\xi''$ are characters cannot be removed in Proposition~\ref{hx:prop:cofaces}. For $n=0$, the coface identity $d^{\,1}_1\circ d^{\,0}_0=d^{\,1}_0\circ d^{\,0}_0$ becomes
\[
 T[\xi'v](x,y)=\xi'(x)\xi'(y)v.
\]
Likewise, the coface identity $d^{\,1}_2\circ d^{\,0}_1=d^{\,1}_1\circ d^{\,0}_1$ becomes
\[
 T[\xi''v](x,y)=\xi''(x)\xi''(y)v.
\]
These equalities must hold for every $v\in M$ and every $x,y\in G$; they are exactly the conditions defining $\xi'$ and $\xi''$ as characters of $T$. For example, consider the Cauchy difference $L$ on a semigroup $G$. Suppose the $R$-module $M$ in which our functions take their values contains an element $v$ with $v+v\neq0$. For the constant function $c_v(x)=v$, we have
\[
 L[c_v](x,y)=v-v-v=-v\neq v=1\cdot1\cdot v.
\]
Thus $1$ is not a character of $L$, so taking $\xi'=1$ or $\xi''=1$ makes the corresponding coface identity fail.
\end{remark}

\section{Contracting homotopies}\label{sec:contractions}
\begin{theorem}\label{hx:thm:contraction}
Let $T:\mathcal H^1\to\mathcal H^2$ be an associative $R$-linear operator whose lifts satisfy (\ref{eq:operator-exchange}). Let $a_1,\dots,a_k\in G$ and $c_1,\dots,c_k,r\in R$, and suppose that, for every $f\in\mathcal H^{1}$ and every $x\in G$,
\begin{equation}\label{hx:eq:left}
\sum_{\nu=1}^{k}c_\nu\,T[f](a_\nu,x)=r\,f(x).
\end{equation}
For $m\ge1$ let $s^m\colon\mathcal H^{m}\to\mathcal H^{m-1}$ be defined by
\[
(s^m\psi)(x_1,\dots,x_{m-1}):=\sum_{\nu=1}^{k}c_\nu\,\psi(a_\nu,x_1,\dots,x_{m-1}),
\]
and let $s^0:=0$. 
\begin{enumerate}
\item[\rm (i)] Then $s^{m+1}\circ d^{\,m}_T+d^{\,m-1}_T\circ s^m=r\cdot\mathrm{id}$ on $\mathcal H^{m}$, for every $m\ge1$;
\item[\rm (ii)] If $T$ has a weight $\kappa$, let $\delta^m=d_T^m+(-1)^m\rho^\kappa_m$ be the differential of its right complex. Then $s^{m+1}\circ\delta^{m}+\delta^{m-1}\circ s^m=r\cdot\mathrm{id}$ on $\mathcal H^{m}$, for every $m\ge0$;
\item[\rm (iii)] If multiplication by $r$ is an $R$-automorphism $\alpha_r$ of $M$, then the inner complex has the contracting homotopy $h^1=0$ and $h^m=\alpha_r^{-1}\circ s^m$ for $m\geq2$. If $\kappa$ is a weight of $T$, its right complex has the same formula for every $m\geq1$, together with $h^0=0$. In particular $T$ is injective, with $f=h^2(T[f])$ for every $f\in\mathcal H^{1}$.
\end{enumerate}
\end{theorem}

\begin{proof}
(i) Each $s^m$ is a homomorphism of $R$-modules. We first show that
\begin{equation}
 s^{m+1} \circ d_T^m+d_T^{m-1}\circ s^m=r\operatorname{id}_{\mathcal H^m}
 \qquad(m\geq1).\label{ct:scaled-homotopy}
\end{equation}
Fix $f\in \mathcal H^m$ and write $\mathbf{x}=(x_1,\ldots,x_m)$. Expanding $d_T^m$ gives
\[
\begin{aligned}
 ((s^{m+1}\circ d_T^m)f)(\mathbf{x})
 &=\sum_{\nu=1}^k c_\nu(d_T^mf)(a_\nu,x_1,\ldots,x_m)\\
 &=\sum_{i=1}^m(-1)^{i+1}((s^{m+1}\circ T_m^{[i]})f)(\mathbf{x}).
\end{aligned}
\]
For $i=1$, the function $t\mapsto f(t,x_2,\ldots,x_m)$ belongs to $\mathcal H^1$. Using (\ref{hx:eq:left}), we obtain
\[
\begin{aligned}
 ((s^{m+1}\circ T_m^{[1]})f)(\mathbf{x})
 &=\sum_{\nu=1}^k c_\nu T_m^{[1]}[f](a_\nu,x_1,\ldots,x_m)\\
 &=\sum_{\nu=1}^k c_\nu T[f(\cdot, x_2, \ldots, x_m)](a_\nu,x_1)
=rf(\mathbf{x}).
\end{aligned}
\]
For $2\leq i\leq m$, 
using the definition of the lift and the $R$-linearity of $T$, we get
\[
\begin{aligned}
 ((s^{m+1}\circ T_m^{[i]})f)(\mathbf{x})
 &=\sum_{\nu=1}^k c_\nu(T_m^{[i]}[f])(a_\nu,x_1,\ldots,x_m)\\
 &=\sum_{\nu=1}^k c_\nu T\big[f(a_\nu,x_1,\ldots,x_{i-2},\cdot,x_{i+1},\ldots,x_m)\big](x_{i-1},x_i)\\
 &=T\Big[\sum_{\nu=1}^k c_\nu f(a_\nu,x_1,\ldots,x_{i-2},\cdot,x_{i+1},\ldots,x_m)\Big](x_{i-1},x_i)\\
 &=T\big[ s^m f(x_1,\ldots,x_{i-2},\cdot,x_{i+1},\ldots,x_m)\big](x_{i-1},x_i)\\
 &=((T_{m-1}^{[i-1]}\circ s^m)f)(\mathbf{x}).
\end{aligned}
\]
Thus, for $m\geq2$, substituting $j=i-1$ in the remaining sum gives
\[
\begin{aligned}
 s^{m+1}\circ d_T^m
 &=r\operatorname{id}_{\mathcal H^m}+\sum_{i=2}^m(-1)^{i+1}T_{m-1}^{[i-1]}\circ s^m\\
 &=r\operatorname{id}_{\mathcal H^m}+\sum_{j=1}^{m-1}(-1)^{j+2}T_{m-1}^{[j]}\circ s^m
 =r\operatorname{id}_{\mathcal H^m}-d_T^{m-1}\circ s^m.
\end{aligned}
\]
For $m=1$, (\ref{hx:eq:left}) gives $s^2\circ T=r\operatorname{id}_{\mathcal H^1}$.
This proves (\ref{ct:scaled-homotopy}) in every degree.

(ii) For $m\ge1$, $f\in\mathcal H^m$ and $x_1,\ldots,x_m\in G$, we have
\[
\begin{aligned}
 \bigl((s^{m+1}\circ\rho_m^{\kappa})f\bigr)(x_1,\ldots,x_m)
 &=\sum_{\nu=1}^{k}c_\nu\,\kappa\,f(a_\nu,x_1,\ldots,x_{m-1})\\
 &=\bigl((\rho_{m-1}^{\kappa}\circ s^m)f\bigr)(x_1,\ldots,x_m).
\end{aligned}
\]
Hence, by (i), for $m\ge1$,
\[
s^{m+1}\delta^m=r\cdot\mathrm{id}-d^{\,m-1}_Ts^m+(-1)^m\rho^{\kappa}_{m-1}s^m=r\cdot\mathrm{id}-\delta^{m-1}s^m .
\]
For $m=0$ and $v\in M$ we have $s^1\delta^0v=s^1(\kappa c_v)=\kappa\bigl(\sum_\nu c_\nu\bigr)v$. On the other hand, (\ref{hx:eq:left}) for $f=c_v$ becomes $\kappa\bigl(\sum_\nu c_\nu\bigr)v=rv$, because $T[c_v]=\kappa c_v$.

(iii) The maps are $R$-linear, and applying $\alpha_r^{-1}$ pointwise to (i) and (ii) gives the corresponding homotopy identities. For the inner complex, $h^1=0$, and (i) in degree one gives $h^2\circ T=\mathrm{id}_{\mathcal H^1}$, which proves that $T$ is injective. For the right complex, the map $h^1\colon\mathcal H^1\to M$ is given by
\[
 h^1f=\alpha_r^{-1}\left(\sum_{\nu=1}^{k}c_\nu f(a_\nu)\right),
\]
and (ii) gives $\delta^0\circ h^1+h^2\circ\delta^1=\mathrm{id}_{\mathcal H^1}$ in degree one.
\end{proof}

\begin{remark}\label{hx:rem:mirror}
We can define a similar statement in the second variable. Suppose that $\sum_{\nu}c_\nu\,T[f](x,a_\nu)=r\,f(x)$ for every $f$ and every $x$, and let $(s^m\psi)(x_1,\dots,x_{m-1}):=\sum_{\nu}c_\nu\,\psi(x_1,\dots,x_{m-1},a_\nu)$. Then $s^{m+1}\circ d^{\,m}_T-d^{\,m-1}_T\circ s^m=(-1)^{m+1}r\cdot\mathrm{id}$. When $\alpha_r$ is an automorphism, a contracting homotopy of the inner complex is given by $h^1=0$ and $h^m=(-1)^m\alpha_r^{-1}\circ s^m$ for $m\geq2$. If $T$ has a weight $\kappa$, the same identity holds with $\delta^m=-\lambda^{\kappa}_m+d_T^m$ in place of $d_T^m$. When $\alpha_r$ is an automorphism, a contracting homotopy of the corresponding left complex is given by
\[
 h^0=0,\qquad h^m=(-1)^m\alpha_r^{-1}\circ s^m\quad(m\geq1).
\]
\end{remark}

\begin{remark}\label{ct:division}
The assumption on $\alpha_r$ concerns its action on $M$; it does not require $r$ to be a unit of $R$. When $R$ is a field and $r\neq0$, its inverse is simply multiplication by $r^{-1}$.
\end{remark}
\begin{remark}\label{ct:D}
Associativity of $T$ and the exchange law (\ref{eq:operator-exchange})
do not imply that its  inner cochain complex (\ref{eq:operator-complex})
is exact in every positive degree. For instance, let $G$ be a monoid
with identity $e$, let $M$ be a non-zero $R$-module, and define
\[
 D[f](x,y)=f(xy)-f(x)-f(y)+f(e).
\]
This is the multiplicative form of the operator considered in
\cite[Proposition~3.14]{PRT}. Let $\chi=D[f]$. Then
$\chi(e,z)=\chi(x,e)=0$, and both $D_2^{[1]}\chi$ and $D_2^{[2]}\chi$
expand to
\[
 f(xyz)-f(xy)-f(xz)-f(yz)+f(x)+f(y)+f(z)-f(e).
\]
Thus $D$ is associative. Its lifts satisfy the exchange law
(\ref{eq:operator-exchange}), as explained in \cite[Remark~3.6]{PRT}.

For $0\neq v\in M$, let $c_v$ be the constant $m$-cochain with value
$v$. Since $D$ annihilates constant functions, every lift annihilates
$c_v$, so $d_D^mc_v=0$. However, $D[\varphi](e,e)=0$ for
every function $\varphi$, so every coboundary of degree $m\geq2$
vanishes at $(e,\ldots,e)$. In degree $1$, the only $1$-coboundary of the inner complex of $D$ is the zero cochain.
Consequently, for every $m\geq1$, $c_v$ is an $m$-cocycle of
 the inner complex of $D,$ which is not an $m$-coboundary. Thus the cohomology of
 the inner complex of $D$ is non-zero in every positive degree.
\end{remark}

\section{Applications}\label{sec:applications}
\subsection{Composition operators and the two embeddings}
Let $*:G\times G\to G$ be associative. The composition operator $T_*$ is associative and satisfies the exchange law; hence by (\ref{eq:operator-complex}) we have an inner complex.
\begin{proposition}\label{ct:unit}
If $e*x=x$ for every $x\in G$, the inner complex of $T_{*}$ has the contracting homotopy $h^1=0$ and
\[
 (h^mf)(x_1,\ldots,x_{m-1})=f(e,x_1,\ldots,x_{m-1})\quad(m\geq2).
\]
If $x*e=x$ for every $x\in G$, a contracting homotopy is $h^1=0$ and
\[
 (h^mf)(x_1,\ldots,x_{m-1})=(-1)^mf(x_1,\ldots,x_{m-1},e)\quad(m\geq2).
\]
\end{proposition}
\begin{proof}
Apply Theorem~\ref{hx:thm:contraction} or Remark~\ref{hx:rem:mirror}, with one evaluation, coefficient $1$ and $r=1$.
\end{proof}
For a monoid $(G,*,e)$, \cite[Theorem~6.9]{PRT} states that $T_*[f]=E$ is solvable if and only if
\[
 E(x*y,z)=E(x,y*z)\qquad(x,y,z\in G).
\]
This is precisely the $2$-cocycle condition $d^2_{T_*}E=0$, and the unique solution is $f(t)=E(t,e)$. Proposition~\ref{ct:unit} gives a contracting homotopy in every positive degree.

The projection $x*y=x$ gives $J_1$ and $x*y=y$ gives $J_2.$ Every $e\in G$ is a right identity for the first projection and a left identity for  the second projection. Their inner complexes are contractible, with $h^1_{J_1}=h^1_{J_2}=0$ and, for $m\geq2$,
\[
\begin{aligned}
 (h^m_{J_1}f)(x_1,\ldots,x_{m-1})
   &=(-1)^m f(x_1,\ldots,x_{m-1},e),\\
 (h^m_{J_2}f)(x_1,\ldots,x_{m-1})
   &=f(e,x_1,\ldots,x_{m-1}).
\end{aligned}
\]

\subsection{Sincov equations}
\begin{corollary}[Sincov equations of every order]\label{hx:cor:sincov}
Let $S$ be a non-empty set and $A$ an abelian group. Let $\operatorname{Maps}(S^0,A):=A$ and, for $n\ge0$, let $\delta^n\colon\operatorname{Maps}(S^n,A)\to\operatorname{Maps}(S^{n+1},A)$ be defined by
\[
(\delta^n\psi)(x_0,\dots,x_n):=\sum_{i=0}^{n}(-1)^i\,\psi(x_0,\dots,\widehat{x_i},\dots,x_n).
\]
Fix $a\in S$ and let $(h^m\psi)(x_1,\dots,x_{m-1}):=\psi(a,x_1,\dots,x_{m-1})$ for $m\ge1$, and $h^0:=0$. Then $\delta^{n+1}\circ\delta^n=0$ and $\delta^{m-1}\circ h^m+h^{m+1}\circ\delta^m=\mathrm{id}$ for every $m\ge0$. Consequently, for $n\ge1$ and $E\in\operatorname{Maps}(S^{n+1},A)$, the equation $\delta^nI=E$ has a solution $I\in\operatorname{Maps}(S^n,A)$ if and only if $\delta^{n+1}E=0$, and  in this case its solutions are the functions
\[
I=h^{n+1}E+\delta^{n-1}g,\qquad g\in\operatorname{Maps}(S^{n-1},A).
\]
\end{corollary}

\begin{proof}
Apply Theorem~\ref{hx:thm:contraction}, ii) - iii) with $G=S$, $R=\mathbb{Z}$, $M=A$, $T=J_2$, $\kappa=1$, $k=1$, $a_1=a$ and $c_1=r=1$. The hypothesis (\ref{hx:eq:left}) holds because $J_2[f](a,x)=f(x)$, and the right complex of $(J_2,1)$ is the complex of the statement, by Example~\ref{hx:ex:characters}{\rm (b)}. If $\delta^{n+1}E=0$, then $E=\delta^nh^{n+1}E+h^{n+2}\delta^{n+1}E=\delta^n(h^{n+1}E)$, and two solutions differ by an element of $\operatorname{Ker}\delta^n=\operatorname{Im}\delta^{n-1}$.
\end{proof}

For $n=2$ the equation $\delta^2f=E$ is the inhomogeneous Sincov equation $f(y,z)-f(x,z)+f(x,y)=E(x,y,z)$, and the corollary gives the criterion and solution set of \cite[Theorems~1 and~2]{Mad}, with the corresponding sign convention. The case $n=3$ gives the compatibility equation studied in \cite[Section~4]{Mad}.

\subsection{The d'Alembert operator}
D'Alembert functional equation on groups was studied in \cite{Ka}.
Let $G$ be an abelian group and let $P[f](x,y)=f(x+y)+f(x-y)$, as in Section~\ref{sec:preliminaries}.
\begin{proposition}\label{ct:dalembert}
If $\alpha_2,$ multiplication by $2$ is an $R$-automorphism of $M$, the inner complex of $P$ has the contracting homotopy $h^1=0$ and
\[
 (h_P^mf)(x_1,\ldots,x_{m-1})
 =(-1)^m\alpha_2^{-1}\bigl(f(x_1,\ldots,x_{m-1},0)\bigr)\quad(m\geq2).
\]
The left complex of $(P,2)$ has the same formula for every $m\geq1$.
\end{proposition}
\begin{proof}
Since $P[f](x,0)=2f(x)$ and $2$ is a weight of $P$, apply Remark~\ref{hx:rem:mirror}.
\end{proof}

\section{The Cauchy and Jordan--von Neumann operators}\label{sec:means}
By Proposition~\ref{hx:prop:twist}{\rm (i)} and Example~\ref{hx:ex:characters}{\rm (a)},
the inner complex of $L$ is, in positive degrees, the group cochain complex of $G$ with
coefficients in the trivial $G$-module $M$, with all differentials multiplied by $-1$.
Hence its cohomology in degree $n\geq1$ is $\mathrm{H}^n(G;M)$. Its degree-one cocycles
are the additive functions. The degree-one cocycles corresponding to $Q$ are the quadratic functions, that is, the
solutions of the quadratic functional equation $f(x+y)+f(x-y)=2f(x)+2f(y)$; in the form
of the parallelogram law, this equation goes back to the characterisation of inner
product spaces by Jordan and von Neumann \cite{Jo}. The finite evaluation criterion of Theorem~\ref{hx:thm:contraction}{\rm(iii)} implies that $T$ is injective. Consequently, it cannot apply to $L$ on a function module containing a non-zero additive function, or to $Q$ on one containing a non-zero quadratic function. Invariant means provide a common proof for $L$ and $Q$ on suitable spaces of functions.

Let $G$ be an abelian group and let $\mathcal F^1\subseteq M^G$ be an $R$-submodule containing all constant functions and satisfying
\[
 \tau_xf\in\mathcal F^1\qquad(f\in\mathcal F^1,\ x\in G),
 \qquad (\tau_xf)(a)=f(a+x).
\]
In other words, translating a function in $\mathcal F^1$ gives another function in $\mathcal F^1$. A \textit{translation-invariant me}an on $\mathcal F^1$ is an $R$-linear map $\mu:\mathcal F^1\to M$ satisfying
\[
 \mu(c_v)=v,\qquad \mu(\tau_xf)=\mu(f)
 \qquad(v\in M,\ f\in\mathcal F^1,\ x\in G).
\]
An algebraic mean on all functions is not assumed to be positive or continuous. On bounded scalar functions we will use a mean of norm one. Invariance under inversion,  that is sometimes included in the usual definition of a mean, is not needed in this paper.

\begin{example}[Finite groups]\label{ex:finite-group-mean}
If $G$ has order $n$ and multiplication by $n$ is an automorphism of $M$, then
\[
 \mu(f)=\alpha_n^{-1}\left(\sum_{a\in G}f(a)\right)
\]
is a translation-invariant mean on all functions. It fixes constants because the sum of $n$ copies of $v$ is $nv$, and translations permute $G$.
\end{example}
\begin{proposition}\label{hx:prop:means}
Let $G$ be an abelian group, let $K$ be a field of characteristic zero and let $M$ be a non-zero vector space over $K$. There is a $K$-linear translation-invariant mean on $M^{G}$ if and only if $G$ is a torsion group.
\end{proposition}

\begin{proof}
Let $\mathcal{C}$ be the space of constant functions and $\mathcal{W}$ the span of the functions $\tau_gf-f$, with $g\in G$ and $f\in M^G$. A mean vanishes on $\mathcal{W}$ and is the identity on $\mathcal{C}\cong M$, so a mean exists if and only if $\mathcal{C}\cap \mathcal{W}=0$. When $\mathcal{C}\cap \mathcal{W}=0,$ a mean $\mu$ is defined by choosing a complement $U$ with $M^G=\mathcal{C}\oplus \mathcal{W}\oplus U$ and taking \[\mu(c_v+w+u)=v, c_v\in \mathcal{C}, w\in \mathcal{W}, u\in U, v\in V.\]

Suppose that $G$ is a torsion group and let $c_v=\sum_{j=1}^{k}(\tau_{g_j}f_j-f_j)\in \mathcal{C}\cap \mathcal{W}$. This form includes scalar coefficients, since $a(\tau_gf-f)=\tau_g(a f)-af,$ for any $a\in K, f\in M^G, g\in G.$ The subgroup $F$ generated by $g_1,\dots,g_k$ is finite, and summing over $t\in F$ gives $|F|\,v=0$, because each translation by $g_j$ permutes $F,$ so $v=0$.

Conversely, let $g\in G$ be an element of infinite order and let $v\in M$ be non-zero. Choose a set of representatives of the cosets of the subgroup generated by $g$ and define $f(t+kg):=k\,v$ for $t$ a representative and $k$ an integer. Then $\tau_gf-f=c_v$, so $c_v$ is a non-zero element of $\mathcal{C}\cap \mathcal{W}$, and no mean exists.
\end{proof}
Similarly, the above  Proposition also holds  for $K$ a field of characteristic $p>0,$ with the additional condition that $G$ has no element of order $p.$

\begin{example}[An infinite torsion group]
For $G=\bigoplus_{j\geq1}\mathbb Z/2\mathbb Z$ and any vector space $M$ over a field of characteristic zero, Proposition~\ref{hx:prop:means} gives a mean on all functions. In its construction one may choose a complement $U$ with $M^G=\mathcal{C}\oplus \mathcal{W}\oplus U$ and define $\mu(c_v+w+u)=v$. This choice is not canonical. For $G=\mathbb Z$ and $M=\mathbb R$, no such mean exists: $f(n)=n$ satisfies $\tau_1f-f=c_1$.
\end{example}

\begin{proposition}\label{hx:prop:meancontraction}
Let $G$ be an abelian group, let $M$ be an $R$-module and let $T$ be either the Cauchy difference $L$, with $r:=-1$, or the Jordan--von Neumann operator $Q$, with $r:=-2$; in the second case suppose that multiplication by $2$ is an automorphism of $M$. Let $\mathcal F^{n}\subseteq\mathcal H^{n}$, $n\ge1$, be $R$-submodules  such that $\mathcal F^{1}$ contains the constant functions and let $\mu\colon\mathcal F^{1}\to M$ be a translation-invariant mean on $\mathcal F^{1}.$ We assume that:
\begin{enumerate}
\item[\rm (a)] $T^{[i]}_n(\mathcal F^{n})\subseteq\mathcal F^{n+1}$ for $1\le i\le n$;
\item[\rm (b)] for $m\ge2$, $\psi\in\mathcal F^{m}$ and $x_1,\dots,x_{m-1}\in G$, the function $a\mapsto\psi(a,x_1,\dots,x_{m-1})$ lies in $\mathcal F^{1}$, and the function $s^m\psi\colon(x_1,\dots,x_{m-1})\mapsto\mu\bigl(a\mapsto\psi(a,x_1,\dots,x_{m-1})\bigr)$ lies in $\mathcal F^{m-1};$
\item[\rm (c)] for $T=Q$, dividing a function in $\mathcal F^n$ pointwise by $2$ gives a function in $\mathcal F^n$ for every $n\geq1$.
\end{enumerate}
 Then, with $s^1:=0$, the maps $h^1=0$ and $h^m:=\alpha_r^{-1}\circ s^m$ for $m\geq2$ form a contracting homotopy of the complex $(\mathcal F^{n},d^{\,n}_T)_{n\ge1}$.
\end{proposition}

\begin{proof}
For $f\in\mathcal F^1$ and fixed $x\in G$, the function $a\mapsto T[f](a,x)$ belongs to $\mathcal F^1$. It is
\[
 \tau_xf-f-c_{f(x)}\quad(T=L),\qquad
 \tau_xf+\tau_{-x}f-2f-2c_{f(x)}\quad(T=Q).
\]
Translation invariance and normalisation give $\mu(a\mapsto T[f](a,x))=rf(x)$.
For $m\geq2$, $f\in\mathcal F^m$ and $\mathbf x=(x_1,\ldots,x_m)$, the definition of the first lift therefore gives
\[
\begin{aligned}
 ((s^{m+1}T_m^{[1]})f)(\mathbf x)
 &=\mu\bigl(a\mapsto T[t\mapsto f(t,x_2,\ldots,x_m)](a,x_1)\bigr)\\
 &=rf(\mathbf x).
\end{aligned}
\]
Here $t\mapsto f(t,x_2,\ldots,x_m)$ is a function in $\mathcal F^1$ by (b).
For $2\leq i\leq m$, linearity of $\mu$ and the formulas of $L$ or $Q$ give
\[
\begin{aligned}
 &((s^{m+1}T_m^{[i]})f)(\mathbf x)\\
 &=\mu\bigl(a\mapsto
 T[t\mapsto f(a,x_1,\ldots,x_{i-2},t,x_{i+1},\ldots,x_m)](x_{i-1},x_i)\bigr)\\
 &=T[t\mapsto\mu(a\mapsto f(a,x_1,\ldots,x_{i-2},t,x_{i+1},\ldots,x_m))](x_{i-1},x_i)\\
 &=((T_{m-1}^{[i-1]}s^m)f)(\mathbf x).
\end{aligned}
\]
Each function in the variable $a$ in the preceding calculation belongs to $\mathcal F^1$ by (b). For $T=L$, its defining formula is a linear combination of three evaluations of a function; for $T=Q$, it is a linear combination of four evaluations. By the $R$-linearity of $\mu$, the mean of each such sum is the sum of the corresponding means, with the same coefficients. This gives the middle equality above.

For $m\geq2$ and $f\in\mathcal F^m$, we now expand $d_T^m$ and use the two identities just proved:
\[
\begin{aligned}
 (s^{m+1}\circ d_T^m)f
 &=s^{m+1}\left(\sum_{i=1}^{m}(-1)^{i+1}T_m^{[i]}f\right)\\
 &=\sum_{i=1}^{m}(-1)^{i+1}(s^{m+1}\circ T_m^{[i]})f\\
 &=rf+\sum_{i=2}^{m}(-1)^{i+1}(T_{m-1}^{[i-1]}\circ s^m)f\\
 &=rf-\sum_{j=1}^{m-1}(-1)^{j+1}T_{m-1}^{[j]}(s^mf)\\
 &=rf-d_T^{m-1}(s^mf),
\end{aligned}
\]
Thus
\[
 d_T^{m-1}\circ s^m+s^{m+1}\circ d_T^m
 =r\operatorname{id}_{\mathcal F^m}\qquad(m\geq2).
\]
For $m=1$, the identity for $\mu$ at the start of the proof gives, for every $f\in\mathcal F^1$ and $x\in G$,
\[
 ((s^2\circ T)f)(x)=\mu\bigl(a\mapsto T[f](a,x)\bigr)=rf(x).
\]
Since $s^1=0$ and $d_T^0=0$, the same identity therefore holds in degree one.

Finally, $\alpha_r$ is an automorphism on each $\mathcal F^m$, and the $R$-linearity of $d_T^m$ implies that it commutes with the map $\alpha_r^{-1}$. Hence, for every $m\geq1$ and $f\in\mathcal F^m$,
\[
\begin{aligned}
 (d_T^{m-1}\circ h^m+h^{m+1}\circ d_T^m)f
 &=\alpha_r^{-1}\bigl(d_T^{m-1}(s^mf)+s^{m+1}(d_T^mf)\bigr)\\
 &=\alpha_r^{-1}(rf)=f.
\end{aligned}
\]
This proves the contracting homotopy identity. Invariance under inversion is not needed.
\end{proof}

\begin{corollary}\label{hx:cor:torsion}
Let $G$ be an abelian torsion group and let $M$ be a vector space over a field of characteristic zero. Let $T$ be $L$ with $r=-1$ or $Q$ with $r=-2.$ Then the inner complex of $T$ is contractible. In particular a function $\psi\colon G^2\to M$ is of the form $T[f]$ if and only if $T^{[1]}_2[\psi]=T^{[2]}_2[\psi]$. Moreover, $f$ is unique and it is given by $f(x)=r^{-1}\mu\bigl(a\mapsto\psi(a,x)\bigr)$ for any translation-invariant mean $\mu$ on $M^G$.
\end{corollary}

\begin{proof}
A mean exists by Proposition~\ref{hx:prop:means}, and Proposition~\ref{hx:prop:meancontraction} applies with $\mathcal F^{n}=\mathcal H^{n}$.
\end{proof}
For $T=L$, Corollary~\ref{hx:cor:torsion} recovers the vanishing of $\mathrm{H}^n(G;M)$,
$n\geq1$, for a torsion abelian group $G$ and a vector space $M$ over a field of
characteristic zero. In degree two it is a special case of a theorem of Davison and Ebanks
\cite{DavisonEbanks1998}, which holds for periodic abelian semigroups and uniquely
divisible targets; see also \cite[Section~6]{PRT}. We have not found the case $T=Q$ in the
literature.
\begin{corollary}\label{hx:cor:bounded}
Let $G$ be an abelian group, let $K$ be $\mathbb{R}$ or $\mathbb{C}$, let $M=K$, and let $\mathcal B^{n}$ be the space of bounded functions $G^n\to K,$ with respect to the usual supremum norm $\lVert \cdot \rVert_\infty$. Let $T$ be $L$ or $Q$, and let $r=-1$ or $r=-2$, respectively. Then the complex $(\mathcal B^{n},d^{\,n}_T)_{n\ge1}$ is contractible, by a homotopy with $\lVert h^m\psi\rVert_\infty\le\lVert\psi\rVert_\infty/|r|$.
\end{corollary}

\begin{proof}
Every abelian group is amenable \cite{Greenleaf}: there is a $K$-linear translation-invariant mean $\mu$ on $\mathcal B^{1}$ with $|\mu(f)|\le\lVert f\rVert_\infty$. The conditions of Proposition~\ref{hx:prop:meancontraction} hold for $\mathcal F^{n}=\mathcal B^{n}$.
\end{proof}

\begin{corollary}[stability in every degree]\label{hx:cor:stability}
Let $G$ be an abelian group, let $T$ be $L$ or $Q$, with $r=-1$ or $r=-2$, respectively, let $m\ge1$ and $\varepsilon\ge0.$ Let $K=\mathbb{R}$ or $K=\mathbb{C}$ and let $\psi\colon G^m\to K$ be an arbitrary function, such that $|(d^{\,m}_T\psi)(x)|\le\varepsilon$ for all $x\in G^{m+1}$. Then there is a function $\psi'\colon G^m\to K$ with $d^{\,m}_T\psi'=0$ and $|\psi(x)-\psi'(x)|\le\varepsilon/|r|$ for all $x\in G^m$.
\end{corollary}

\begin{proof}
The function $\chi:=d^{\,m}_T\psi$ lies in $\mathcal B^{m+1}$ and $d^{\,m+1}_T\chi=0$. By Corollary~\ref{hx:cor:bounded}, $\chi=d^{\,m}_T(h^{m+1}\chi)$ with $\lVert h^{m+1}\chi\rVert_\infty\le\varepsilon/|r|$. Let $\psi':=\psi-h^{m+1}\chi$.
\end{proof}

For $m=1$ and $T=L$, Corollary~\ref{hx:cor:stability} is the stability of the Cauchy
equation for scalar functions on an abelian group, with the constant of Hyers's theorem
\cite{Hyers1941}; the connection between stability and amenability is studied in
\cite{Forti1987}. For $m=1$ and $T=Q$ it is the stability of the quadratic functional
equation with the constant $\varepsilon/2$, due to Skof \cite{Skof1983} on normed spaces
and to Cholewa \cite{Cholewa1984} on abelian groups, in both cases for functions with values
in a Banach space; see also \cite{Yang2004} for amenable groups. For $m=2$ the corollary
says that a function which satisfies the cocycle identity of $T$ up to $\varepsilon$ is
within $\varepsilon/|r|$ of a function which satisfies it exactly. For $T=L$,
Corollary~\ref{hx:cor:bounded} expresses the vanishing of the bounded cohomology of abelian
groups with real coefficients, a special case of the vanishing for amenable groups
\cite{Gromov1982}.

\begin{remark}\label{hx:rem:stabfinite}
The same argument applies to Theorem~\ref{hx:thm:contraction} when $R=K$ is $\mathbb{R}$ or $\mathbb{C}$ and $M$ is a normed space: there $\lVert h^m\psi\rVert_\infty\le\bigl(\sum_\nu|c_\nu|/|r|\bigr)\lVert\psi\rVert_\infty$. For the Sincov equations the homotopy is an evaluation, so the argument applies to every normed space $A$ with the constant $1$: if $\lVert\delta^nI\rVert_\infty\le\varepsilon$, then $I':=\delta^{n-1}h^nI$ satisfies $\delta^nI'=0$ and $\lVert I-I'\rVert_\infty\le\varepsilon$.
\end{remark}

For the finite group in Example~\ref{ex:finite-group-mean}, when multiplication by $2n$ is invertible, the contracting homotopy for $Q$ is
\[
 (h_Q^mf)(x_1,\ldots,x_{m-1})
 =-\lambda_{2n}^{-1}\left(\sum_{a\in G}f(a,x_1,\ldots,x_{m-1})\right),\quad m\geq2.
\]
The finite evaluation criterion gives the same expression because $\sum_a Q[f](a,x)=-2nf(x)$. For $L$, the corresponding identity is $\sum_aL[f](a,x)=-nf(x)$.

Under the hypotheses of Corollary~\ref{hx:cor:torsion}, or for bounded scalar data as in Corollary~\ref{hx:cor:bounded}, the equation $Q[f]=E$ is solvable in the stated function space exactly when
\[
\begin{aligned}
 d_Q^2E=0\quad\Longleftrightarrow\quad
 E(x+y,z)+E(x-y,z)-2E(y,z)\\
 =E(x,y+z)+E(x,y-z)-2E(x,y)
 \qquad(x,y,z\in G).
\end{aligned}
\]
The solution in that space is unique and is $f(x)=-\tfrac12\mu(a\mapsto E(a,x))$. For bounded data, arbitrary unbounded solutions may also exist; every such solution is this bounded solution plus an element of $\operatorname{Ker}Q$ in the unrestricted space.
For real data of class $C^2$, the integral reconstruction of \cite{PaicuPopaRus} concerns a different function space and does not require boundedness. No continuity or measurability of the bounded solution is asserted by the invariant-mean construction.

\backmatter

\bibliography{sn-bibliography_pojar_todea}
\section*{Statements and Declarations}
\subsection*{Funding}
No funding was received to assist with the preparation of this manuscript.
\subsection*{Competing Interests}
The authors have no competing interests to declare that are relevant to the content of
this article.
\subsection*{Data Availability}
Data sharing is not applicable to this article, as no datasets were generated or analysed
during the current study.
\subsection*{Use of AI Tools}
The authors used the large language model Claude (Anthropic) in the preparation of this
manuscript: to check the results and their proofs, to search and check
the literature, and to revise the text. The authors have verified all the
statements, proofs and references, and take full responsibility for the content of the
article.
\end{document}